\documentclass[12pt]{article}
\usepackage{}
\usepackage{amssymb}
\usepackage{amsmath}
\usepackage{amsthm}
\usepackage{amsfonts}
\usepackage{mathrsfs}
\usepackage{color}
\newtheorem{thm}{Theorem}[section]
\newtheorem{prop}{Proposition}[section]
\newtheorem{lem}{Lemma}[section]
\newtheorem{rem}{Remark}[section]
\newtheorem{cor}{Corollary}[section]
\newtheorem{defn}{Definition}[section]
\newtheorem{exm}{Example}[section]
\newtheorem{ass}{Assumption}[section]

\numberwithin{equation}{section} \allowdisplaybreaks[4]
\begin{document}
\date{}
\pagestyle{plain}
\title{ Continuous-time zero-sum  Markov games with control and stopping}
 \author{Xin Guo$^a$ and Zewu Zheng$^b$
\thanks{X. Guo's email:  guox87@mail.sysu.edu.cn; Corresponding author (Z.W. Zheng)'s email: zhengzw@link.cuhk.edu.hk}  \\
   $^a$School of Science,  Sun Yat-Sen University, P.R. China\\
  $^b$Department of Statistics, the Chinese University of HongKong, P.R. China}

 \maketitle \underline{}

{\bf Abstract}  This paper studies the zero-sum discounted game for continuous-time jump processes with unbounded transition rates.  Besides the players can take their control actions, an additional feature in this paper is  that the players can  stop the process (subject to some constrains)  and the payoff functions are allowed to be unbounded from above and from below. Basing on the stopping constrains, we derive a so-called constrained Shapley equation. Under suitable conditions imposed on the game's {\it primitive data}, we not only establish the existence of a solution to the constrained Shapley equation, but also find some characterization of the solution. By constructing stopping time and using the characterization, from the constrained Shapley equation we prove the existence of the value and $\epsilon (\geq 0)$-Nash equilibrium of the game, and also find efficient algorithms to compute the value and $\varepsilon$-Nash equilibrium. Finally, we illustrate our results with an example.

\vspace{0.3cm}

\vspace{0.3cm}

 \setlength{\baselineskip}{0.25in}

\section{Introduction}

Zero-sum  stochastic games with only  control, which means that the transition mechanisms and payoffs of the games can be controlled by players and the players can not be allowed to quit the games, have been widely studied in the
literature; see, for instance, \cite{BG-2014, BGV-2015, CG-23, GGPP23,OL0, JN-2006} for the discrete-time case;  \cite{GPS-22,GLZ-19,GZ-17,XO05,XO07, HLG-19,WC:2022} for  the continuous-time case; \cite{HGW-23,LS92,ML-2008,MS-2015} for  the  semi-Markov case; and \cite {B92,JL-2015, K03} for the stochastic differential games.  These games do not exhaust the variety of the zero-sum stochastic games with control, but are typical in theory.  On the other hand, zero-sum stochastic games with only stopping was introduced by Dynkin \cite{Dy65}. Such games do not have any control and are also called Dynkin games, which have been investigated in  \cite{HM-14,Kit95,RS-01,SS-06}  and references therein for the discrete time case, and in \cite{De-18,LS-05,M84,S-82,TV-02} and their references for the continuous-time case. Moreover, due to the fact that players may have the option of quitting the games, zero-sum stochastic games with only control have been extended to those with both control and stopping, which are the combination and generalization of the both stochastic games with only  control and the Dynkin games with only stopping, which have been studied  in \cite{GM07,PS-20}. The existence of the value and a Nash equilibrium for the discounted games with control and stopping is ensured in \cite{GM07} for the case of discrete-time and bounded payoff (reward/cost) functions, and in \cite{PS-20}  for the continuous-time and nonnegative payoff rates.  In reality, there are many situations such as the controlled queueing systems and birth-death processes, in which the payoff functions may be unbounded from above and from below  \cite{BG-2014,XO07,GuoABP:2010,GZ-19,OL0,HLG-19,JN-2006}. Thus, it is desirable  for practical applications to extend the main results in  \cite{PS-20}  for nonnegative reward to the more general case that the payoff rates are  unbounded from above and from below. Furthermore, it is important and required to compute the values and Nash equilibria of the games with stopping and control, which  has not been considered in \cite{GM07,PS-20}.

In spirit of \cite{GM07,PS-20},  we will further study the continuous-time  zero-sum stochastic game with control and stopping, and obtain the following contributions: 1) The payoff functions here are allowed to be unbounded from above and from below, which is an extension of the non-negative reward rates in \cite{PS-20}; 2) the comparison condition between two stopping payoffs in \cite{PS-20} has been dropped; 3) the policies here can be history-dependent, while the randomized stationary policies are considered in \cite{PS-20}; 4)  we first present efficient algorithms for computing the value and $\epsilon$-Nash equilibria.

 	Precisely, first of all, we find a suitable growth condition on the transition and payoff rates, which   is not only used to ensure the finiteness of the performance  and the  non-explosiveness of  the underlying jump processes, but also an  extension of the corresponding ones in \cite{PS-20}. Second, using  the game's primitive data, we construct an increasing sequence of functions, and prove that the limit of the increasing sequence solves the Shapley equation, which is constrained by the so-called terminal payoffs in the game (e.g., Theorem \ref{Th-3.1} below).  After establishing some  characterizations of the solution to the constrained Shapley equation  in Lemmas \ref{Le-4.1} and \ref{Le-4.2} below, we prove the existence  of the value and a Nash equilibrium over the class of all history-policies (e.f., Theorem \ref{Th-4.1} below), while stationary policies are restricted in \cite{PS-20}. The conditions for our Theorems  \ref{Th-3.1} and \ref{Th-4.1} are different from those in \cite{PS-20}, and the comparison assumption  in \cite{PS-20,S-82} has been dropped here; see Remarks \ref{Rem-4.1} and \ref{Rem-6.1} below, for details. Third, considering that the value of the game is unknown, in order to give suitable algorithms and their  efficient stopping rules for computing the value and $\varepsilon$-Nash equilibrium,  we further construct another decreasing sequence of functions with a novel initial value from  the game's primitive data, and also prove that the limits of the decreasing and incasing sequences equal the value of the game. By the difference between the decreasing and increasing sequences, we provide an efficient  stopping rule for approximate computation of the value of the game;  see Theorems \ref{Th-5.1} and \ref{Th-5.2} as well as the algorithm-I below. Using the approximate value of the game, we  find a method for computing the $\varepsilon$-Nash equilibrium; see Theorem \ref{Th-5.2} and the algorithm-II below. The two algorithms are new and based on the game's primitive data, and thus they can be efficiently implemented.

The rest of this paper is organized as follows.  Section 2  states the game model and the associated game problem. We give some preliminary facts in Section 3. Our results on the existence and computation of the value and Nash equilibrium of the game are given in Sections 4 and 5, respectively. To illustrate our results, we give some  examples in Section 6.

\section{The game model}

{\bf Notation.} If $X$ is a Borel, we denote by ${\cal{B}}(X)$ its Borel $\sigma$--algebra,  and by ${\rm P}(X)$ the set of all probability measures on ${\cal{B}}(X)$ endowed with the topology of weak convergence.

 In this section we introduce the following model of a continuous-time two-person zero-sum stochastic game with control and stopping:
\begin{eqnarray}
 \{ S, (A(i)\subset A, B(i)\subset B, i\in S), q(\cdot|j,a,b), (r(i,a,b), g_1(i),g_2(i)) \}, \label{2.1}
\end{eqnarray}
where $S$ is a denumerable {\it state space}; $A(i)$ and $B(i)$ are the sets of feasible controls in state $i$  of player 1 and player 2, $A$ and $B$ are their  control spaces, respectively. They  are assumed to be Borel spaces.   Let
\begin{eqnarray}
 \mathbb{K}:=\{(i,a,b)| i\in S, a\in A(i), b\in B(i) \}. \label{2.2}
 \end{eqnarray}
The element $q(\cdot|i,a,b)$ in (\ref{2.1}) denotes  {\it transition
 rates},  and so it has the following properties:
\begin{description}
\item[$\bullet$]  For each fixed $(i,a,b)\in \mathbb{K},$ $\,q(\cdot|i,a,b)$ is a signed measure on $S$, whereas for each fixed $j\in S$, $q(j|\cdot)$ is a real-valued Borel measurable function on $\mathbb{K}$;
\item[$\bullet$]  $0\leq q(j|i,a,b)<\infty$ for all $(i,a,b)\in \mathbb{K}$ and $ i\not=j\in S$; and
\item[$\bullet$]  $q(S|i,a,b)=0 \ {\rm and} \ 0\leq q(i,a,b):=-q(i|i,a,b)<\infty $  for all $(i,a,b)\in \mathbb{K}$.
\end{description}
Furthermore, the model  is assumed to be {\it stable}, which means that
\begin{eqnarray}
q(i):=\sup_{(a,b) \in A(i)\times B(i)}q(i,a,b)<\infty \label{2.3}
\end{eqnarray}
for each $ i \in S$.

The payoff function  $r(i,a,b)$ is a real-valued function on $\mathbb{K}$.

Finally, real-valued functions $g_k(i) (k=1,2)$  denote the terminal payoff functions when  player $k$  stops the game.

To formalize continuous-time jump processes  $\{x_t, t\geq 0\}$  of the game, let
$\Omega_0:=(S\times(0,\infty))^{\infty}$,
$\Omega:=\Omega_0\bigcup\{(i_0,\theta_{1},i_1,\ldots,\theta_k,i_k,\infty,\Delta,\infty, \ldots)|$ $\ i_0\in S,  i_l\in S,\theta_{l}\in(0,\infty),$
for each $1\leq l\leq k,  k\geq1$\} (with
some $\Delta\not\in S$),  $\mathcal{F}$  the Borel  $\sigma$-algebra on  $\Omega$.
Then we obtain the measurable space $(\Omega,\mathcal{F})$. For
each $k\geq 0$ and $\omega:=(i_0,\theta_1,i_1,\ldots,\theta_k,i_k,\ldots) \in
\Omega$, let
  $h_k(\omega):=(i_0,\theta_1,i_1,\ldots,\theta_k,i_k)$ (denoting  the $k$-component internal history), and define
\begin{eqnarray*}
T_{0}(\omega):=0, \ \
T_{k+1}(\omega):=\theta_{1}+\theta_{2}+\ldots+\theta_{k+1}, \  T_{\infty}(\omega):=\lim_{k\rightarrow\infty}T_{k}(\omega); \ \ \
X_k(\omega):=i_k.
\end{eqnarray*}
 Then, the state process $\{x_t,t\geq 0\}$ on $(\Omega,\mathcal{F})$ is given as follows: for each $t\geq 0,\omega\in \Omega$,
\begin{eqnarray*}
x_t(\omega):=
 \begin{cases}
    X_k(\omega), &   ~\mbox{if $T_k(\omega)\le t<T_{k+1}(\omega)$}, \\
     \Delta, &  ~\mbox{if $t\ge T_{\infty}(\omega)$}.
    \end{cases}
\end{eqnarray*}

In what follows, the argument $\omega$ is always omitted. Evidently, $T_{k}$ ($k\geq 1$) denotes the $k$-th jump moment of
$\{x_t\}$,  $i_{k-1}$ is the state of the process on
$[T_{k-1},T_k)$, and $\theta_{k}$ plays the role of the sojourn
time at state $i_{k-1}$. We formally put
$q(\cdot|\Delta,a_\Delta,b_\Delta):\equiv 0$,
$r(\Delta,a_\Delta,b_\Delta):\equiv 0$, $S_\Delta:=S\bigcup\{\Delta\}$,
$A(\Delta):\equiv\{a_\Delta\}, B(\Delta):\equiv\{b_\Delta\},A_\Delta:=A\cup\{a_\Delta\}, B_\Delta:=A\cup\{b_\Delta\}$,
where $a_\Delta\notin A$ and $b_\Delta\notin B$ are isolated points.

 {\rm  A (control) policy $\pi^1$ of  player $1$ is given as follows: for each $t\geq 0, \omega\in \Omega$,
\begin{eqnarray*}
\pi^1(da|\omega,t)=I_{\{0\}}(t)\pi^1_0(da|h_0(\omega))+\sum_{k\geq0}I_{(T_k(\omega),T_{k+1}(\omega)]}(t) \pi^1_k(da|h_k(\omega),t-T_k(\omega))+ I_{[T_{\infty},\infty)}(t)\delta_{a_\Delta}(da),
\end{eqnarray*}
where $I_E$ denotes the indicator function on any set $E$, $\pi^{1}_0(da|i_0)$ is a stochastic kernel on $A$ given $S$,
$\pi^{1}_k(k\geq 1)$ are stochastic kernels on $A$ given $(S\times
(0,\infty))^{k+1}$ such that $\pi^{1}_k(A(i_k)|h_k(\omega),t-T_k(\omega))=1$,  and $\delta_{a_\Delta}(da)$ denotes the Dirac
measure at the point $a_\Delta$.

 A   policy $\pi^1$ for player 1 is
called Markov if there is a stochastic kernel $\pi^1(da|t,i)$ on $A_\Delta$ given
$[0,\infty)\times S_\Delta$ such that $\pi^1(da|\omega,t)=\pi^1(da|t,i)$ and
$\pi^1(A(i)|t, i)\equiv 1$. We will denote by $\pi^1=\pi^1(da|t,i)$
a Markov policy. If a Markov policy $\pi^1(da|t,i)$ is independent of time $t$, then it is called stationary, and will be written as $\pi^1(da|i)$.}

Denote by $\Pi_1$ and $\Pi_{s}^1$ the sets of all policies and stationary policies for player 1. The sets of all policies $\Pi_2$ and all
stationary policies $\Pi_s^2$ for player 2 are defined, with  $B(i)$ in lieu of $ A(i)$.

Let ${\cal{F}}_t (t\geq 0)$ denote the natural filtration of $\{x_t: t\geq 0\}$, that is, ${\cal{F}}_t$ is  the sigma-algebra generated by $(x_s, s\leq t)$. We denote by $\Phi$  the set of all finite stopping time with respective to ${\cal{F}}_t$.

 \begin{defn} {\rm A strategy for player $k\in\{1,2\}$ is a pair $(\pi^k,\phi^k)$, where $\pi^k\in\Pi_k$ and $\phi^k\in\Phi$. }
 \end{defn}

Using the notation above, we  next give  the intuitive description of the game. The players 1 and 2  observe {\it
continuously} the current state of the system. Whenever the system
is at state $i_0\in S$ at initial time $t_0=0$, players $k (=1,2)$ independently choose
actions $a\in A(i_0)$ and $b\in B(i_0)$ according to their  policies $\pi^1_0(da|i_0,t)$ and $\pi^2_0(db|i_0,t)$ at time $t$,
respectively. As a consequence of this, the following happens: (1)
player 1 receives an immediate reward at rate $r(i_0,a,b)$ from player 2; and (2) after the system stays in state $i_0$ for  time $\theta_1$ with the exponential distribution $e^{-\int_0^t\int_{A(i_0)\times B(i_0)}q(i_0,a,b)\pi^1_0(da|i_0,s)\pi^2_0(db|i_0,s)ds}dt$, and then it first jumps to a new state $i_1 (\not=i_0)$ at time $t$  with the probability $\frac{\int_{A(i_0)\times B(i_0)}q(i_1|i_0,a,b)\pi_0^1(da|i_0,t)\pi_0^2(db|i_0,t)}{\int_{A(i_0)\times B(i_0)}q(i_0,a,b)\pi^1_0(da|i_0,t)\pi^2_0(db|i_0,t)}$. Thus, the history $h_1=(i_0,\theta_1,i_1)$ is observed.  After the $n-$th jump,  a history of states and sojourn times $h_n=(i_0, \theta_1, i_{1},\ldots,\theta_n,i_n)$ is observed. Players $k$ independently choose
actions $a\in A(i_n)$ and $b\in B(i_n)$ according to their  policies $\pi^1_n(da|h_n,t)$ and $\pi^2_n(db|h_n,t)$ at time $t$. Consequently, the system stays at $i_n$ for the holding time $\theta_{n+1}$  with the exponential distribution $e^{-\int_0^t\int_{A(i_n)\times B(i_n)}q(i_n,a,b)\pi^1_n(da|i_n,s)\pi^2_n(db|i_n,s)ds}dt$, and then jumps to a new  state $i_{n+1}(\not= i_n)$ at time $t$ with  probability $\frac{\int_{A(i_n)\times B(i_n)}q(i_{n+1}|i_n,a,b)\pi_n^1(da|h_n,t)\pi_n^2(db|h_n,t)}{\int_{A(i_n)\times B(i_n)}q(i_n,a,b)\pi^1_0(da|i_n,t)\pi^2_0(db|i_n,t)}$. The game repeats from the new state $i_{n+1}$ and goes on in this way. On the other hand, each player can stop the game at any time. If player 1 stops the game  when the state is $i$  at  time $\phi^1$, then  player $1$ reveives a payoff at rate $g_1(i)$; whereas, if player 2 stops the game when the state is $i$  at time $\phi^2$, then player 2 receives the payoff at rate $g_2(i) $. Player $1$  tries to maximize her
accumulated expected discounted reward, while player 2 wishes
to minimize the same.

For any initial distribution $\gamma$ on $S$ and  a pair of policies $(\pi^1,\pi^2)\in \Pi_1 \times \Pi_2$, there exists a unique probability measure
$\mathbb{P}_\gamma^{\pi^1,\pi^2}$ on the measurable  space $(\Omega,\mathcal{F})$ (see, for instance,  \cite{GPS-22,GLZ-19,GuoABP:2010,HGW-23,HLG-19,PZ2011a}).  Let
$\mathbb{E}_\gamma^{\pi^1,\pi^2}$ be its corresponding expectation
operator, and write $\mathbb{E}_\gamma^{\pi^1,\pi^2}$ as $\mathbb{E}_i^{\pi^1,\pi^2}$  when $\gamma$ is a Dirac
measure concentrated at $i\in S$ (i.e., $\gamma(i)=1, \gamma(j)=0$ for all $j\not=i)$.

  Then, given any fixed discount factor $\alpha>0$, for  each pair of  strategies $(\pi^1,\phi^1)\in \Pi_1 \times \Phi$, $(\pi^2,\phi^2)\in \Pi_2 \times \Phi$, and $i\in S$, the infinite horizon {\it discounted } criterion $J(\cdot,
\cdot,\cdot)$  is defined as
\begin{eqnarray}
J(i,\pi^1,\phi^1,\pi^2,\phi^2)=&\mathbb{E}_i^{\pi^1,\pi^2}\left[\int_{0}^{\phi^1\wedge\phi^2} \int_{A}\int_{B}e^{-\alpha t}r(x_t(\omega),a,b)\pi^1(da|\omega,t)\pi^2(db|\omega,t)dt \right. \nonumber \\
 & \ \ \ \ +\left.e^{-\alpha (\phi^1\wedge\phi^2)}\left(g_1(x_{\phi^1})I_{\{\phi^1\leq\phi^2\}}+ g_2(x_{\phi^2})I_{\{\phi^1>\phi^2\}}\right) \right]  \label{3.1}
\end{eqnarray}
provided that the expectations are well defined, where $c\wedge d:=\min\{c,d\}$ for real numbers $c$ and $d$.

As is well known, the functions on $S$ defined as
\begin{eqnarray*}
\underline{J}(i)&:=&\sup_{(\pi^1,\phi^1)\in \Pi_1\times\Phi} \inf_{(\pi^2,\phi^2)\in
\Pi_2\times\Phi} J(i,\pi^1,\phi^1,\pi^2,\phi^2), \ \   \ {\rm and} \\
\overline{J}(i)&:=& \inf_{(\pi^2,\phi^2)\in \Pi_2\times\Phi} \sup_{(\pi^1,\phi^1)\in
\Pi_1\times\Phi} J(i,\pi^1,\phi^1,\pi^2,\phi^2) \ \ \ \ (i\in S), \label{3.2}
\end{eqnarray*}
are called the {\it lower value} and the {\it upper value},
respectively, of the  game. It is clear that $\underline{J}(i)\leq \overline{J}(i).$

\noindent
\begin{defn} If $\underline{J}(i)=\overline{J}(i)$ for all $i\in S$, then the
{\it common}  function is called the  value of the game and is
denoted by $J(i)$.
\end{defn}

 \begin{defn} Suppose that the game has a value
 $J(i)$. Then a strategy $(\pi^1_*,\phi^1_*)\in \Pi_1\times\Phi$ is said
 to be optimal for player 1 if
 \begin{eqnarray}
 \inf_{(\pi^2,\phi^2) \in \Pi_2\times\Phi} J(i,\pi^1_*,\phi^1_*,\pi^2,\phi^2)=J(i) \ \ \ \
 \forall \ i\in S. \label{4.3}
\end{eqnarray}
Similarly, $(\pi^2_*,\phi^2_*) \in \Pi_2\times\Phi$ is optimal for player 2 if
\begin{eqnarray}
 \sup_{(\pi^1,\phi^1)\in \Pi_1\times\Phi} J(i,\pi^1,\phi^1,\pi^2_*,\phi^2_*)=J(i) \ \ \ \
 \forall \ i\in S. \label{4.4}
\end{eqnarray}
If $(\pi^k_*,\phi^k_*)\in \Pi_k\times\Phi$ is optimal for player $k=1,2$, then
$(\pi^1_*,\phi^1_*;\pi^2_*,\phi^2_*)$ is called a Nash equilibrium.

Moreover, given an $\epsilon>0$, a pair of  strategies  $(\pi^1_\varepsilon,\phi^1_\varepsilon;\pi^2_\varepsilon,\phi^2_\varepsilon)$  is called  an  $\varepsilon$-Nash equilibrium if
$$\inf_{(\pi^2,\phi^2)\in\Pi_2\times \Phi}J(i,\pi^1_\varepsilon,\phi^1_\varepsilon,\pi^2,\phi^2) \geq J(i)-\varepsilon, \  {\rm and}  \ \sup_{(\pi^1,\phi^1)\in\Pi_1\times \Phi} J(i,\pi^1,\phi^1,\pi^2_\varepsilon,\phi^2_\varepsilon) \leq J(i)+\varepsilon \ \ \ \ \forall i\in S. $$
\end{defn}

 The aim of this paper is to give conditions for the existence and computation of the value and $\epsilon$-Nash equilibrium.

\section{Preliminaries}

 In this section, we present some   preliminary facts for our arguments below.

First, for the regularity of the process $\{x_t,t\geq 0\}$ and the finiteness of the performance $ J(x,\pi^1,\phi^1,\pi^2,\phi^2)$,  as in \cite{GPS-22,GLZ-19,XO07,GuoABP:2010,HGW-23,HLG-19,PZ2011a}, we need the following condition, which is the generalization of the bounded transition rates, and   which is  satisfied by all the examples in \cite{GPS-22,GLZ-19,XO07,GuoABP:2010,HGW-23,HLG-19,PZ2011a}.

\begin{ass}\label{As-1}
{\rm There exist a real-valued  function $V_0\geq1$ on $S$ and constants
$c_0>0$, $b_0\geq 0$, $M_0>0$ such that:
\begin{description}
\item[(a)] \  $\sum_{j\in S}V_0(j)q(j|i,a,b)\leq c_0V_0(i)+b_0,$ \emph{\rm {for all}} $(i,a,b)\in \mathbb{K}$;
\item[(b)] $\max \{q(i),|r(i,a,b)|, |g_1(i)|,|g_2(i)|\} \leq M_0V_0(i)$ for all $i\in S$, with $q(i)$ as in (\ref{2.3});
\item[(c)] The discount factor $\alpha$ satisfies that $\alpha>c_0$.
 \end{description}}
\end{ass}
The following  lemma summarizes some consequences of Assumption \ref{As-1}.
\begin{lem}\label{Le-3.1} {\rm Under Assumption \ref{As-1}, for each $(\pi^1,\pi^2)\in\Pi_1\times\Pi_2$, the following assertions hold.
\begin{description}
\item[(a)]   $\mathbb{P}_{i}^{\pi^1,\pi^2}(x_t\in S)=1$,   for each $t\geq 0$.
\item[(b)] $\mathbb{E}_i^{\pi^1,\pi^2}[\int_0^\infty \int_{A}\int_{B}e^{-\alpha t}|r(x_t,a,b)|\pi^1(da|\omega,t)\pi^2(db|\omega,t)dt] \leq \frac{b_0M_0}{\alpha(\alpha-c_0)}+\frac{M_0}{\alpha-c_0}V_0(i)$   for all  $i\in S$, with $M_0,V_0$ as in Assumption \ref{As-1};
\end{description}}
\end{lem}
\begin{proof} These results follow from   Proposition 3.1 in \cite{GuoABP:2010,PZ2011a}.
\end{proof}
Lemma \ref{Le-3.1}(a) and Lemma \ref{Le-3.1}(b)   imply that the process $\{x_t, t\geq 0\}$ is regular (i.e., non-explosive) and that the performance criterion $J(x,\pi^1,\phi^1,\pi^2,\phi^2)$ is defined well, respectively. Our arguments below need the analog of the
Ito-Dynkin formula for the   process $\{x_t, t\geq 0\}$. To serve this,  as in \cite{GPS-22,GLZ-19,XO07,GuoABP:2010,HGW-23,HLG-19,PZ2011a}, we introduce some additional conditions and notations.
\begin{ass}\label{As-2} {\rm
Let the function $V_0$ be as in Assumption \ref{As-1}.
   There exist a real-valued  function $V_1\geq 1$ on $S$ and constants $c_1>0$, $ b_1\geq0$ and $M_1>0$ such that
\begin{description}
\item[(a)] $\sum_{j\in S}V_1(j)q(j|i,a,b)\leq
c_1V_1(i)+b_1$,  for all $(i,a,b)\in \mathbb{K}$;
\item[(b)]  $ V_0(i)q(i)\leq M_1V_1(i)$ for all $i\in S$,  with
$q(i)$ as in (\ref{2.3}).
\end{description}}
\end{ass}

For the function $V_0$ from Assumption \ref{As-1}, a function $u$ on $S$ is called $V_0$-bounded if
the $V_0$-weighted norm
 of $u$, $\|u\|_{V_0}:=\sup_{i\in S}\frac{|u(i)|}{V_0(i)}$, is finite. We denote by $M_{V_0}(S)$ the Banach space
 of all $V_0$-bounded functions on $S$.

 Moreover,  for $i,j\in S, a\in A(i), b\in B(i), \lambda\in P(A(i))$ and $\mu\in P(B(i)), \pi^k\in\Pi_s^k(k=1,2)$, let
\begin{eqnarray}
&& q(j|i,\lambda,\mu):=\int_{A(i)}\int_{B(i)} q(j|i,a,b)\mu(db)\lambda(da), \ \ r(i,\lambda,\mu):=\int_{A(i)}\int_{B(i)} r(i,a,b)\mu(da)\lambda(da), \ \ \ \ \ \  \ \ \label{5.3} \\
&& q(j|i, a,\mu):=q(j|i,\delta_a(\cdot),\mu), \ \ \ \ \ \ \ \ \  \  \ \ \ \ \ \ \  \ \ \ \ \ \ \ \ \   r(i,a,\mu):=r(i,\delta_a(\cdot),\mu), \nonumber \\
&& q(j|i, \lambda,b):=q(j|i,\lambda,\delta_b(\cdot)),  \ \ \ \ \ \ \ \ \  \  \ \ \ \ \ \ \  \ \ \ \ \   \ \ \ \  r(i,\lambda,b):=r(i,\lambda,\delta_b), \nonumber\\
&& q(j|i, \pi^1,\mu):=q(j|i,\pi^1(\cdot|i),\mu), \ \ \ \ \ \ \ \ \  \  \ \ \ \ \ \ \  \ \ \ \   \   r(i,\pi^1,\mu):=r(i,\pi^1(\cdot|i),\mu), \nonumber \\
&& q(j|i,\lambda,\pi^2):=q(j|i,\lambda,\pi^2(\cdot|i)),  \ \ \ \ \ \ \ \ \  \  \ \ \ \ \ \ \  \ \ \ \  \ \ \  r(i,\lambda,\pi^2):=r(i,\lambda,\pi^2(\cdot|i)), \nonumber
\end{eqnarray}
which will be used, where $\delta_x(\cdot)$ denotes the  Dirac measure concentrated at the point $x$.

In addition to the assumptions above, to solve the constrained Shapley equation (\ref{C-E}) below, we introduce the standard continuity-compactness condition:

\begin{ass}\label{As-3} {\rm For each $i,j\in S$, the following holds:
\begin{description}
\item[(a)] $A(i)$ and $B(i)$ are compact;
 \item[(b)] $r(i, a,b), q(j|i,a,b)$ and $\sum_{j\in S} V_0(j)q(j|i,a,b)$ are continuous in $(a,b)\in A(i)\times B(i)$.
\end{description}}
\end{ass}
Obviously, Assumption \ref{As-3} implies that $r(i, \lambda,\mu), q(j|i,\lambda,\mu)$ and $\sum_{j\in S} V_0(j)q(j|i,\lambda,\mu)$ are continuous in $(\lambda,\mu)\in P(A(i))\times P(B(i))$ (for any fixed $i\in S$).

With the data $c_0,b_0,M_0, V_0$ as in Assumption \ref{As-1}, let
\begin{eqnarray}
\mathbb{I}_\alpha u(i):=\sup_{\lambda\in P(A(i))}\inf_{\mu\in P(B(i))}\bigg\{\int_{A(i)}\int_{B(i)}  \mathbb{I}_\alpha u(i,a,b)\mu(db)\lambda(da)\bigg\} \ \ \ \ \forall i\in S, \   \label{I}
\end{eqnarray}
where, for $a\in A(i), b\in B(i), u\in  M_{V_0}(S)$
 \begin{eqnarray}
 \mathbb{I}_\alpha u(i,a,b):=\frac{r(i,a,b)}{\alpha+M_0V_0(i)}+\frac{M_0V_0(i)}{\alpha+M_0V_0(i)}\sum_{j\in S}u(j)\left[\frac{q(j|i,a,b)}{M_0V_0(i)}+\delta_i(j)\right].  \label{I-a}
   \end{eqnarray}
  Using  $\mathbb{I}_{\alpha}u(i)$,  we define the operator $\mathbb{T}_\alpha$ on $M_{V_0}(S)$ by
\begin{eqnarray}
\mathbb{T}_\alpha u(i):=\max\{\min\{\mathbb{I}_\alpha u(i), g_2(i)\}, g_1(i)\} \ \ \ \forall i\in S, \label{T}
\end{eqnarray}
and then construct  a sequence of functions $\hat u_n$ on $S$  recursively as:
\begin{equation}\label{Un}
\hat u_0(x):=g_1(i),   \ \ \ \hat u_n(i):=\mathbb{T}_\alpha \hat u_{n-1}(i)=\max\{\min\{\mathbb{I}_\alpha \hat u_{n-1}(i), g_2(i)\}, g_1(i)\},   \ \ \ {\rm for \ } i\in S, n\geq 1.
\end{equation}
\begin{thm}\label{Th-3.1} {\rm Under Assumptions \ref{As-1}, \ref{As-2} and \ref{As-3},  the following assertions  hold.
\begin{description}
\item[(a)] $\hat u_{n+1}\geq \hat u_n\geq g_1$ for $n\geq 0$, and thus the limit $u^*(i):=\lim_{n\to\infty} \hat u_n(i)$ exists for each $i\in S$;
 \item[(b)] The function  $u^*(i)$ on $S$ is in $M_{V_0}(S)$ and  solves the following constrained Shapley equation:
\begin{eqnarray}
\begin{cases}
 u^*(i)=\max\{\min\{\mathbb{I}_\alpha u^*(i), g_2(i)\}, g_1(i)\}   \label{C-E}\\
 g_1(i)\leq u^*(i)\leq \max\{g_1(i),g_2(i)\}, \ \ \  \ \  i\in S.
    \end{cases}
    \end{eqnarray}
\end{description}
}
\end{thm}
\begin{proof} (a) Since   $\hat u_0(i):=g_1(i)$ for all $i\in S$, we have $$\hat u_1(i)=\mathbb{T}_\alpha \hat u_0(i)=\max\{\min\{\mathbb{I}_\alpha g_1(i), g_2(i)\}, g_1(i)\}\geq g_1(i)=\hat u_0(i) \ \ \ \ \forall i\in S,$$
which,  together with the monotonicity of $\mathbb{T}_\alpha$, gives $\hat u_{n+1}\geq \hat u_n$ for all $n\geq 0.$ This means (a) is true.

(b) Let $L:=\max\{M_0, M_0(\alpha-c_0)\}$. For  $i\in S$, let $w_0(i):= \frac{b_0L}{\alpha(\alpha-c_0)}+\frac{L}{\alpha-c_0}V_0(i)$. Then,   by  (\ref{I-a}) and  Assumption \ref{As-1} we have
 \begin{eqnarray}
|\mathbb{I}_\alpha w_0(i,a,b)|&\leq&\frac{|r(i,a,b)|}{\alpha+M_0V_0(i)}+\frac{M_0V_0(i)}{\alpha+M_0V_0(i)}\sum_{j\in S}\left(\frac{b_0L}{\alpha(\alpha-c_0)}+\frac{LV_0(j)}{\alpha-c_0}\right) \left[\frac{q(j|i,a,b)}{M_0V_0(i)}+\delta_i(j)\right] \nonumber \\
&=& \frac{|r(i,a,b)|}{\alpha+M_0V_0(i)}+\frac{M_0V_0(i)}{\alpha+M_0V_0(i)} \left[\frac{b_0L}{\alpha(\alpha-c_0)}+ \frac{LV_0(i)}{(\alpha-c_0)}+\frac{L\sum_{j\in S}V_0(j)q(j|i,a,b)}{(\alpha-c_0)M_0V_0(i)}\right] \nonumber  \\
 &\leq& \frac{LV_0(i)}{\alpha+M_0V_0(i)}+\frac{M_0V_0(i)}{\alpha+M_0V_0(i)} \left[\frac{b_0L}{\alpha(\alpha-c_0)}+ \frac{LV_0(i)}{(\alpha-c_0)}+\frac{L(c_0V_0(i)+b_0)}{(\alpha-c_0)M_0V_0(i)}\right] \nonumber  \\
 &=& \frac{M_0V_0(i)}{\alpha+M_0V_0(i)}\left[\frac{b_0L}{\alpha(\alpha-c_0)}+\frac{b_0L}{(\alpha-c_0)M_0V_0(i)}\right] \nonumber \\
 && + \frac{LV_0(i)}{\alpha+M_0V_0(i)}+\frac{M_0V_0(i)}{\alpha+M_0V_0(i)} \left[ \frac{LV_0(i)}{\alpha-c_0}+\frac{Lc_0}{(\alpha-c_0)M_0}\right] \ \nonumber \\
  &=& \frac{b_0L}{\alpha(\alpha-c_0)}+\frac{L}{\alpha-c_0}V_0(i)=w_0(i), \label{HG}
\end{eqnarray}
 which,together  the arbitrariness of $(i,a,b)\in \mathbb{K}$ and (\ref{I}), implies that  $|\mathbb{I}_\alpha \hat u_0(i)|\leq |\mathbb{I}_\alpha w_0(i)|\leq w_0(i)$ for all $i\in X$.  Therefore, by $|g_k(i)|\leq M_0V_0(i)\leq w_0(i) (k=1,2)$ and (\ref{T}), we further have  $|\hat u_1|\leq w_0$. Furthermore,  by replacing $w_0$ with $\mathbb{I}_\alpha \hat u_n$, as the arguments for (\ref{HG}), we have $|\hat u_{n+1}|\leq w_0$  for all $n\geq 0$, and thus $u^*=\lim_{n\to\infty} \hat u_n\in M_{V_0}(S)$.

Moreover, since $u^*\geq \hat{u}_n$ for all $n\geq 0$, by the monotonicity of $\mathbb{I}_\alpha$  we have
\begin{eqnarray*}
\hat u_{n+1}(i)=\max\{\min\{\mathbb{I}_\alpha \hat u_n(i), g_2(i)\}, g_1(i)\} \leq \max\{\min\{\mathbb{I}_\alpha u^*(i), g_2(i)\}, g_1(i)\}=\mathbb{T}_\alpha u^*(i) \ \forall i\in S,
\end{eqnarray*}
which, together with letting $n\to\infty$, gives
\begin{eqnarray}
u^*(i)\leq\mathbb{T}_\alpha u^*(i)\label{1} \ \ \forall i\in S.
\end{eqnarray}
On the other hand, for any $i\in S, \lambda\in P(A(i))$,  and $n\geq 1$, there exists $\mu_n\in P(B(i))$ (also depending on the given $i,\lambda$)  such that
\begin{eqnarray}
\hat u_{n+1}(i)&=& \max\{\min\{\sup_{\lambda\in P(A(i))}\inf_{\mu\in P(B(i))}\bigg\{\int_{A(i)}\int_{B(i)}  \mathbb{I}_\alpha \hat u_n(i,a,b)\mu(db)\lambda(da)\bigg\}, g_2(i)\}, g_1(i)\} \nonumber \\
          &\geq& \max\{\min\{\inf_{\mu\in P(B(i))}\bigg\{\int_{A(i)}\int_{B(i)}  \mathbb{I}_\alpha \hat u_n(i,a,b)\mu(db)\lambda(da)\bigg\}, g_2(i)\}, g_1(i)\} \nonumber \\
          &=:& \max\{\min\{\int_{A(i)}\int_{B(i)}  \mathbb{I}_\alpha \hat u_n(i,a,b)\mu_n(db)\lambda(da),g_2(i)\}, g_1(i)\}. \label{AL}
\end{eqnarray}
Since $P(B(i))$ is compact, w.l.o.g. we may suppose that $\mu_n\to \hat\mu\in P(B(i)).$ Therefore, as $\hat u_n\uparrow u^*\in M_{V_0}(S)$ and $\|\hat u_n\|_{V_0}\leq \frac{b_0L}{\alpha(\alpha-c_0)}+\frac{L}{\alpha-c_0}$ for all $n\geq 0$ (by (\ref{HG})),   by Assumption \ref{As-3} and the ``extended Fatou lemma" 8.3.7(b) in
\cite{OL99}, letting $n\to\infty$ in (\ref{AL}) we obtain
 \begin{eqnarray}
u^*(i)&\geq& \max\{\min\{\int_{A(i)}\int_{B(i)}\mathbb{I}_\alpha u^*(i,a,b)\hat\mu(db)\lambda(da), g_2(i)\}, g_1(i)\} \nonumber \\
        &\geq& \max\{\min\{\inf_{\mu\in P(B(i))}\bigg\{\int_{A(i)}\int_{B(i)}  \mathbb{I}_\alpha u^*(i,a,b)\mu(db)\lambda(da)\bigg\}, g_2(i)\}, g_1(i)\} \label{AAA}
\end{eqnarray}
By  the arbitrariness of $\lambda\in P(A(i))$, from (\ref{AAA}) we obtain
 \begin{eqnarray*}
u^*(i)&\geq& \max\{\min\{\sup_{\lambda\in P(A(i))}\inf_{\mu\in P(B(i))}\bigg\{\int_{A(i)}\int_{B(i)}  \mathbb{I}_\alpha u^*(i,a,b)\mu(db)\lambda(da)\bigg\}, g_2(i)\}, g_1(i)\} \nonumber \\
       &=&\max\{\min\{ \mathbb{I}_\alpha u^*(i), g_2(i)\}, g_1(i)\}= \mathbb{T}_\alpha u^*(i),
\end{eqnarray*}
which,together with (a), implies $g_1(i)\leq u^*(i)=\mathbb{T}_\alpha u^*(i)\leq \max\{g_2(i),g_1(i)\}$. Thus,  (b) follows.
\end{proof}

\begin{rem} \label{Rem-3.1} {\rm  Since the operator $\mathbb{T}_\alpha$ here is not contractive,  the Banach fixed point theorem cannot be applied  to establish the existence of solutions to the equation (\ref{C-E}). Instead, here we give a novel structure of the sequence $\{u_n, n\geq 0\}$, which is not used to show the existence of a solution to the  equation (\ref{C-E}), but also can serve  the following computation of the value of the game.}
\end{rem}

\section{ The existence of the value and Nash equilibrium}

In this section we  first characterize  the constrained Shapley equation  (\ref{C-E}), and then  prove the existence of the value and a Nash equilibrium for this game.

  For any  $u\in M_{V_0}(S)$, let
\begin{eqnarray}
\mathbb{H} u(i):=\sup_{\lambda\in P(A(i))} \inf_{\mu\in P(B(i))} \bigg\{r(i,\lambda,\mu)+\sum_{j\in S} u(j)q(j|i,\lambda,\mu) \bigg\} \ \ \   \ \ \forall i\in S.   \label{Sa}
\end{eqnarray}
\begin{lem}\label{Le-4.1} For any $i\in S$ and  $u\in M_{V_0}(S)$, under Assumptions \ref{As-1} and \ref{As-3}, the following holds.
\begin{description}
\item[(a)]  $\mathbb{I}_\alpha u(i)=\frac{\mathbb{H}u(i)-\alpha u(i)}{\alpha+M_0V_0(i)}+u(i)$;
\item[(b)] $\mathbb{H} u(i)>\alpha u(i)$ if and only if $\mathbb{I}_\alpha u(i)>u(i)$;
\item[(c)] $\mathbb{H} u(i)<\alpha u(i)$ if and only if $\mathbb{I}_\alpha u(i)<u(i)$;
\item[(d)] $\mathbb{H} u(i)=\alpha u(i)$ if and only if $\mathbb{I}_\alpha u(i)=u(i)$.
\end{description}
 \end{lem}
 \begin{proof} (a) Given any $i\in S$ and  $u\in M_{V_0}(S)$, by (\ref{I})-(\ref{I-a}) and (\ref{Sa})  we have
 \begin{eqnarray}
\mathbb{I}_\alpha u(i)&=&\frac{1}{\alpha+M_0V_0(i)}[\mathbb{H}u(i)-\alpha u(i)+\alpha u(i)]+\frac{M_0V_0(i)}{\alpha+M_0V_0(i)}u(i) \nonumber \\
                       &=&\frac{\mathbb{H}u(i)-\alpha u(i)}{\alpha+M_0V_0(i)}+u(i), \nonumber
\end{eqnarray}
 which gives (a).

 Moreover, (b)-(d) obviously follow from (a).       \end{proof}

By Lemma \ref{Le-4.1}, we next  characterize  a solution to   the   constrained Shapley equation (\ref{C-E}).

\begin{lem}\label{Le-4.2}  Suppose that a function $u$ in $M_{V_0}(S)$ satisfies  (\ref{C-E}). Then, the followings are true:
\begin{description}
 \item[(a)] If $g_2(i)>u(i)>g_1(i)$ for some $i\in S$, then $\mathbb{H}u(i)=\alpha u(i)$;
\item[(b)]  If $g_2(i)>u(i)$  for some $i\in S$, then $\mathbb{H}u(i)\leq \alpha u(i)$;
\item[(c)] If $g_1(i)<u(i)$  for some $i\in S$, then $\mathbb{H}u(i)\geq \alpha u(i)$.
    \end{description}
 \end{lem}
 \begin{proof} (a) When $g_2(i)>u(i)>g_1(i)$, since (by  (\ref{C-E})) $u(i)=\max\{\min\{\mathbb{I}_\alpha u(i), g_2(i)\}, g_1(i)\}$, we have  $u(i)=\mathbb{I}_\alpha u(i)$. Thus, by Lemma \ref{Le-4.1}(d) we get (a).

 (b) Since $g_2(i)>u(i)$, it follows from (\ref{C-E}) that $u(i)=\max\{\mathbb{I}_\alpha u(i), g_1(i)\}\geq \mathbb{I}_\alpha u(i)$, which, together with Lemma \ref{Le-4.1}(c,d), implies (b).

 (c) Since $g_1(i)<u(i)$, we have   $u(i)=\min\{\mathbb{I}_\alpha u(i),g_2(i)\}\leq \mathbb{I}_\alpha u(i)$, which together with Lemma \ref{Le-4.1}(b,d), gives (c).  \end{proof}

For any  $u$ in $M_{V_0}(S)$ satisfying  (\ref{C-E}), we define the following corresponding two stopping:
\begin{eqnarray}
 \phi^1_u:=\inf\{t|x_t\in D^1_u\}; \ \ \ \ \phi^2_u:=\inf\{t|x_t\in D^2_u\}, \label{4.2}
\end{eqnarray}
where $\inf\emptyset:=+\infty$, and
\begin{eqnarray}
&& D_u^1:=\{i\in S:\ g_1(i)\geq u(i)\}; \  \ \  D_u^2:=\{i\in S:\ g_2(i)\leq u(i)\} \label{4.3}.
 \end{eqnarray}
Moreover,  Assumption \ref{As-3} and the measurable selection theorem in \cite{N85} gives the existence of  $(\pi^1_u,\pi^2_u)\in \Pi_1^s\times \Pi_2^s$ (depending on $u$)  such that
  \begin{eqnarray}
  \mathbb{H} u(i)&=&r(i,\pi^1_u,\pi^2_u)+\sum_{j\in S}u(j)q(j|i,\pi^1_u,\pi^2_u) \label{4.4} \\
              &=&\sup_{\lambda\in P(A(i))}\Big\{r(i,\lambda,\pi^2_u)+\sum_{j\in S} u(j)q(j|i,\lambda,\pi^2_u) \Big\} \label{4.5}  \\
              &=&\inf_{\mu\in P(B(i))}\Big\{r(i,\pi^1_u,\mu)+\sum_{j\in S} u(j)q(j|i,\pi^1_u,\mu) \Big\}  \ \ \ \forall \ i\in S. \label{4.6}
 \end{eqnarray}
We next give the first  main result on the existence of the value and a Nash equilibrium.
\begin{thm}\label{Th-4.1} {\rm Under  Assumptions \ref{As-1},\ref{As-2} and \ref{As-3}, suppose that $u$  is a solution of   (\ref{C-E}), and let $(\pi^1_u,\phi^1_u;\pi^2_u,\phi^2_u)$ be   those satisfying (\ref{4.2})--(\ref{4.6}). Then, the following assertions hold.
\begin{description}
 \item[(a)] The value $J(i)$ of the game exists, and $J(i)=u(i)$ for all $i\in S$;
 \item[(b)]  The pair of strategies $(\pi^1_u,\phi^1_u;\pi^2_u,\phi^2_u)$ is a Nash equilibrium;
 \item[(c)]  With $u^*$ as in Theorem \ref{Th-3.1}, then $u^*(i)=J(i)$  for  $i\in S$ and   $(\pi^1_{u^*},\phi^1_{u^*};\pi^2_{u^*},\phi^2_{u^*})$ is a  Nash equilibrium.
\end{description}}
\end{thm}
\begin{proof} (a-b). Given any  $i\in S, \pi^k \in \Pi^k, \phi^k \in \Phi (k=1,2), \omega\in \Omega, s\geq 0$, by (\ref{4.5})-(\ref{4.6})  we have
 \begin{eqnarray}
  \mathbb{H} u(i)&\leq & \int_{B(i)} r(i,\pi^1_u,b)\pi^2(db|\omega,s)+\sum_{j\in S} \int_{B(i)} u(j)q(j|i,\pi^1_u,b)\pi^2(db|\omega,s)  \ \  \forall i\in S,\ \ \ \  \ \ \label{4.8}\\
  \mathbb{H} u(i) &\geq& \int_{A(i)} r(i,a,\pi^2_u)\pi^1(da|\omega,s)+\sum_{j\in S}\int_{A(i)} u(j)q(j|i,a,\pi^2_u)\pi^1(da|\omega,s) \ \   \forall i\in S.  \ \ \ \  \ \ \label{4.7}
  \end{eqnarray}
Since $g_1(i)\leq u(i)\leq \max\{g_1(i),g_2(i)\}$ for all $i\in S$, by (\ref{4.2}) and (\ref{4.3}), we get
\begin{eqnarray}
  && g_1(x_{\phi^1_u})=u(x_{\phi^1_u}), \  {\rm and} \ \   g_1(x_s)<u(x_s)\leq g_2(x_s) \ \forall s<\phi^1_u;  \label{ST}\\
   && g_2(x_{\phi^2_u})\leq u(x_{\phi^2_u}),  \  {\rm and} \ \  u(x_s)<g_2(x_s)  \ \forall s<\phi^2_u.  \label{ST-1}
\end{eqnarray}
Thus, by  Lemma \ref{Le-4.2} and (\ref{ST})-(\ref{ST-1}) we have
\begin{eqnarray*}
\mathbb{H}u(x_s)\geq \alpha u(x_s)  \ \ \ \forall s<\phi^1_u; \ \ \ \ \ \mathbb{H}u(x_s)\leq \alpha u(x_s) \ \ \ \forall s<\phi^2_u,
\end{eqnarray*}
which, together with (\ref{4.8})-(\ref{4.7}), give
\begin{eqnarray}
 \alpha u(x_s)&\leq & \int_{B(x_s)} r(x_s,\pi^1_u,b)\pi^2(db|\omega,s)+\sum_{j\in S}\int_{B(x_s)} u(j)q(j|x_s,\pi^1_u,b)\pi^2(db|\omega,s)  \ \forall s<\phi^1_u, \ \ \ \ \ \ \   \ \ \label{4.10} \\
  \alpha u(x_s)&\geq& \int_{A(x_s)} r(x_s,a,\pi^2_u)\pi^1(da|\omega,s)+\sum_{j\in S}\int_{A(x_s)} u(j)q(j|x_s,a,\pi^2_u)\pi^1(da|\omega,s) \   \forall s<\phi^2_u. \ \ \ \  \ \ \ \  \label{4.9}
   \end{eqnarray}
   Then, by (\ref{4.10}), we have, for all $s<\phi^1_u$,
\begin{eqnarray*}
-e^{-\alpha s}\int_{B(x_s)} r(x_s,\pi^1_u,b)\pi^2(db|\omega,s)\leq -\alpha e^{-\alpha s}u(x_s)+\sum_{j\in S}\int_{B(x_s)}e^{-\alpha s}u(j)q(j|x_s,\pi^1_u,b)\pi^2(db|\omega,s),
   \end{eqnarray*}
  which, together with  Lemma 3.2 in \cite{GZ-19}, implies
 \begin{eqnarray}
&&-\mathbb{E}_i^{\pi^1_u,\pi^2}\left[\int_{0}^{\phi^1_u\wedge\phi^2\wedge T} \int_{A}\int_{B}e^{-\alpha s}r(x_s,a,b)\pi^1_u(da|x_s)\pi^2(db|\omega,s)ds \right] \nonumber \\
&&\ \  \ \leq \mathbb{E}_i^{\pi^1_u,\pi^2}\left[e^{-\alpha(\phi^1_u\wedge\phi^2\wedge T)} u(x_{\phi^1_u\wedge\phi^2\wedge T})\right]-u(i) \nonumber   \\
&&\ \  \ = \mathbb{E}_i^{\pi^1_u,\pi^2}\left[e^{-\alpha(\phi^1_u\wedge\phi^2\wedge T)}\left(u(x_{\phi^1_u\wedge T})I_{\{\phi^1_u\leq\phi^2\}}+u(x_{\phi^2\wedge T})I_{\{\phi^1_u>\phi^2\}}\right)\right] -u(i) \ \  \forall T>0. \ \ \ \ \ \label{PII}
\end{eqnarray}
Letting $T\to\infty$ in (\ref{PII}), by (\ref{ST})   we have
\begin{eqnarray}
 u(i)&\leq& \mathbb{E}_i^{\pi^1_u,\pi^2}\left[\int_{0}^{\phi^1_u\wedge\phi^2} \int_{A}\int_{B}e^{-\alpha s}r(x_s,a,b)\pi^1_u(da|x_s)\pi^2(db|\omega,s)ds \right. \nonumber \\
  &&+\mathbb{E}_i^{\pi^1_u,\pi^2}\left[e^{-\alpha (\phi^1_u\wedge\phi^2)} \left(u(x_{\phi^1_u})I_{\{\phi^1_u\leq\phi^2\}}+u(x_{\phi^2})I_{\{\phi^1_u>\phi^2\}}\right) \right] \nonumber \\
   &\leq&\mathbb{E}_i^{\pi^1_u,\pi^2}\left[\int_{0}^{\phi^1\wedge\phi^2_u} \int_{A}\int_{B}e^{-\alpha s}r(x_s,a,b)\pi^1_u(da|x_s)\pi^2(db|\omega,s)ds \right] \nonumber \\
   &&+\mathbb{E}_i^{\pi^1_u,\pi^2}\left[e^{-\alpha (\phi^1_u\wedge\phi^2)}\left(g_1(x_{\phi^1_u})I_{\{\phi^1_u\leq\phi^2\}}+g_2(x_{\phi^2})I_{\{\phi^1_u>\phi^2\}}\right) \right]\nonumber \\
    &=&J(i,\pi^1_u,\phi^1_u,\pi^2,\phi^2).       \label{4.13}
\end{eqnarray}
Similarly, by  Lemma 3.2 in \cite{GZ-19} and (\ref{4.9}), we have
 \begin{eqnarray}
&&-\mathbb{E}_i^{\pi^1,\pi^2_u}\left[\int_{0}^{\phi^1\wedge\phi^2_u\wedge T} \int_{A}\int_{B}e^{-\alpha s}r(x_s,a,b)\pi^1(da|\omega,s)\pi^2_u(db|x_s)ds \right]  \nonumber \\
&&\ \ \ \ \geq \mathbb{E}_i^{\pi^1,\pi^2_u}\left[e^{-\alpha(\phi^1\wedge\phi^2_u\wedge T)} u(x_{\phi^1\wedge\phi^2_u\wedge T})-u(i)\right] \ \ \ \ \ \forall T>0. \label{4.12}
\end{eqnarray}
Letting $T\to\infty$ in (\ref{4.12}), by    (\ref{ST-1}) and $u\geq g_1$  we derive
\begin{eqnarray}
 u(i)&\geq& \mathbb{E}_i^{\pi^1,\pi^2_u}\left[\int_{0}^{\phi^1\wedge\phi^2_u} \int_{A}\int_{B}e^{-\alpha s}r(x_s,a,b)\pi^1(da|\omega,s)\pi^2_u(db|x_s)ds \right. \nonumber \\
   &&+\mathbb{E}_i^{\pi^1,\pi^2_u}\left[e^{-\alpha (\phi^1\wedge\phi^2_u)}\left(u(x_{\phi^1})I_{\{\phi^1\leq\phi^2_u\}}+u(x_{\phi^2_u})I_{\{\phi^1>\phi^2_u\}}\right) \right], \nonumber \\
   &\geq &\mathbb{E}_i^{\pi^1,\pi^2_u}\left[\int_{0}^{\phi^1\wedge\phi^2_u} \int_{A}\int_{B}e^{-\alpha s}r(x_s,a,b)\pi^1(da|\omega,s)\pi^2_u(db|x_s)ds \right. \nonumber \\
   &&+\mathbb{E}_i^{\pi^1,\pi^2_u}\left[e^{-\alpha (\phi^1\wedge\phi^2_u)}\left(g_1(x_{\phi^1})I_{\{\phi^1\leq\phi^2_u\}}+g_2(x_{\phi^2_u})I_{\{\phi^1>\phi^2_u\}}\right) \right] \nonumber \\
    &=&J(i,\pi^1,\phi^1,\pi^2_u,\phi^2_u),
\end{eqnarray}
which,together with (\ref{4.13}) and the arbitrariness of  $(\pi^k,\phi^k)\in \Pi^k\times \Phi (k=1,2)$, gives
$$J(i,\pi^1_u,\phi^1_u,\pi^2,\phi^2)\geq u(i)\geq J(i,\pi^1,\phi^1,\pi^2_u,\phi^2_u) \ \ \ \ \forall (\pi^k,\phi^k)\in \Pi^k\times \Phi \  (k=1,2).$$
Thus, we have
$$J(i,\pi^1_u,\phi^1_u,\pi^2_u,\phi^2_u)=u(i)=\sup_{(\pi^1,\phi^1)\in \Pi^1\times \Phi}J(i,\pi^1,\phi^1,\pi^2_u,\phi^2_u)   $$
$$J(i,\pi^1_u,\phi^1_u,\pi^2_u,\phi^2_u)=u(i)=\inf_{(\pi^2,\phi^2)\in \Pi^2\times \Phi}J(i,\pi^1_u,\phi^1_u,\pi^2,\phi^2) .  $$
These mean that the desirable results in (a) and (b) are indeed  true.

(c) Obviously, (c) follows from and (a,b) (just proved) and Theorem \ref{Th-3.1}(b).
\end{proof}

\begin{rem} \label{Rem-4.1}{\rm Theorems \ref{Th-3.1} and \ref{Th-4.1} are based on Assumptions \ref{As-1} and \ref{As-2}, which are rather different from the Assumptions A(1) and A(2) in \cite{PS-20}. Moreover, the comparison condition of ``$\psi_1\geq \psi_2$" of  Assumption (A2) in \cite{PS-20} (i.e., Assumption A(4) in \cite{S-82}) have been dropped in this paper. By the way, an additional assumption, which is similar to Assumption \ref{As-2} above, should be imposed  in \cite{PS-20}. This is because such an assumption (e.g., Assumption C in \cite{XO05})   is required for the usage of Dynkin's formula in the proof of Theorem 3.1 in \cite{PS-20}.}
\end{rem}

\section{On computation of the value and Nash equilibrium}\label{algorithm}

 From the view of applications, it is desirable and important to give computation of the value and Nash equilibrium of  the game. However, to the best of our knowledge, there has no any algorithm for computing them in the existing literature. In  this section,  we make an  attempt to present   efficient algorithms of computing the value and $\epsilon$-Nash equilibrium, which are given in the following subsections.

\subsection{Computation of the value}\label{value-calculation}

 Theorems \ref{Th-3.1} and \ref{Th-4.1} can be used to obtain an approximation of the value $J(i)$ of the game by computing $\hat u_n(i)$, which are given  in (\ref{Un}). However, since the value $J(i)$ has not been known, any stopping rule for such approximation can not be obtained by using $\hat u_n(i)$ only. Thus, in order to establish a stopping rule for computing the value of the game, we  introduce some notations below.

Using $L:=\max\{M_0, M_0(\alpha-c_0)\}$, for  each $n\geq 0$ and $i\in S$, we define  $w_n(i)$ by
\begin{eqnarray}
w_{n+1}(i):=\mathbb{T}_\alpha w_n(i)=\max\{\min\{\mathbb{I}_\alpha w_n(i), g_2(i)\}, g_1(i)\}, \  w_0(i):= \frac{b_0L}{\alpha(\alpha-c_0)}+\frac{L}{\alpha-c_0}V_0(i). \label{W}
\end{eqnarray}
\begin{thm}\label{Th-5.1} {\rm Suppose that Assumptions \ref{As-1}, \ref{As-2}, and \ref{As-3} hold. Then, for the functions $w_n$ on $S$  from (\ref{W}) and $\hat u_n$  in (\ref{Un}),  the following assertions  hold.
\begin{description}
\item[(a)] $w_{n+1}\leq w_n\leq w_0$ for $n\geq 0$, and  the limit $w^*:=\lim_{n\to\infty} w_n$ exists and is in $M_{V_0}(S)$;
 \item[(b)] The $w^*$ above satisfies the constrained Shapley equation (\ref{C-E}), that is
\begin{eqnarray*}
\begin{cases}
 w^*(i)=\max\{\min\{\mathbb{I}_\alpha w^*(i),g_2(i)\}, g_1(i)\} \\
 g_1\leq w^*(i)\leq \max\{g_1(i),g_2(i)\}, \ \  \ \ \ \  i\in S,
    \end{cases}
    \end{eqnarray*}
   and  $w^*(i)=J(i)=u^*(i)$ for all $i\in S$, with $u^*$ as Theorem \ref{Th-3.1};
    \item[(c)]  $\max\{g_2(i),g_1(i)\} \geq w_n(i)\geq J(i)\geq \hat u_n(i)\geq g_1(i)$  and $J(i)=\lim_{n\to\infty} \hat u_n(i)$  for $n\geq 1$ and $i\in S$.
 \end{description}}
\end{thm}
\begin{proof} (a) Since  $w_0(i):= \frac{b_0L}{\alpha(\alpha-c_0)}+\frac{L}{\alpha-c_0}V_0(i)$ for  $i\in S$, by (\ref{HG})  we have $|\mathbb{I}_\alpha w_0(i)|\leq w_0(i)$ for all $i\in S$, which, together with $|g_k(i)|\leq M_0V_0(i)\leq w_0(i) (k=1,2)$ and (\ref{W}), implies that $w_1\leq w_0$. Thus, by the monotonicity of $\mathbb{T}_\alpha$, we have $w_{n+1}\leq w_n$ for all $n\geq 0$.    Furthermore,  by replacing $w_0$ with $\mathbb{I}_\alpha w_n$, as the arguments for (\ref{HG}), we have $|w_{n+1}|\leq w_0$  for all $n\geq 0$, and thus $w^*=\lim_{n\to\infty} w_n\in M_{V_0}(S)$.

(b) Since $w^*\leq w_n$ for all $n\geq 0$, by the monotonicity of $\mathbb{I}_\alpha$  we have
\begin{eqnarray*}
w_{n+1}(i)=\max\{\min\{\mathbb{I}_\alpha w_n(i), g_2(i)\}, g_1(i)\} \geq \max\{\min\{\mathbb{I}_\alpha w^*(i), g_2(i)\}, g_1(i)\}=\mathbb{T}_\alpha w^*(i) \ \forall i\in S,
\end{eqnarray*}
which,  together with letting $n\to\infty$, gives
\begin{eqnarray}
w^*(i)=\lim_{n\to\infty} w_{n+1}(i)\geq \mathbb{T}_\alpha w^*(i)\label{1}  \ \ \ \  \forall i\in S.
\end{eqnarray}
On the other hand, for any $i\in S,\mu\in P(B(i))$,and $n\geq 1$, there exists $\lambda_n\in P(A(i))$ (depending also on the given $i,\mu$)  such that
\begin{eqnarray}
w_{n+1}(i)&=&\max\{\min\{\mathbb{I}_\alpha w_n(i), g_2(i)\}, g_1(i)\} \nonumber \\
          &=& \max\{\min\{\sup_{\lambda\in P(A(i))}\inf_{\mu\in P(B(i))}\bigg\{\int_{A(i)}\int_{B(i)}  \mathbb{I}_\alpha w_n(i,a,b)\mu(db)\lambda(da)\bigg\},g_2(i)\}, g_1(i)\} \nonumber \\
          &\leq& \max\{\min\{\sup_{\lambda\in P(A(i))}\bigg\{\int_{A(i)}\int_{B(i)}\mathbb{I}_\alpha w_n(i,a,b)\mu(db)\lambda(da)\bigg\}, g_2(i)\}, g_1(i)\} \nonumber \\
          &=:& \max\{\min\{\int_{A(i)}\int_{B(i)}  \mathbb{I}_\alpha w_n(i,a,b)\mu(db)\lambda_n(da), g_2(i)\}, g_1(i)\}. \label{AL-1}
\end{eqnarray}
Since $P(A(i))$ is compact, w.l.o.g. we may suppose that $\lambda_n\to\hat\lambda\in P(A(i)).$ Therefore, as $w_n\downarrow w^*\in M_{V_0}(S)$ and $\|w_n\|_{V_0}\leq \frac{b_0L}{\alpha(\alpha-c_0)}+\frac{L}{\alpha-c_0}$ for all $n\geq 0$ (by (\ref{HG})),   by Assumption \ref{As-3} and the ``extended Fatou lemma" 8.3.7(b) in
\cite{OL99}, letting $n\to\infty$ in (\ref{AL-1}) we obtain
 \begin{eqnarray*}
w^*(i )\leq \max\{\min\{\int_{A(i)}\int_{B(i)}\mathbb{I}_\alpha w^*(i,a,b)\mu(db)\hat\lambda(da), g_2(i)\}, g_1(i)\} \ \ \ \forall \mu\in P(B(i)),
       \end{eqnarray*}
which, together with  the arbitrariness of $\mu\in P(B(i))$, gives
\begin{eqnarray}
w^*(i )&\leq&\max\{\min\{\inf_{\mu\in P(B(i))}\bigg\{\int_{A(i)}\int_{B(i)}  \mathbb{I}_\alpha w^*(i,a,b)\mu(db)\hat\lambda(da)\bigg\}, g_2(i)\}, g_1(i)\}  \nonumber \\
        &\leq& \max\{\min\{\sup_{\lambda\in P(A(i))}\inf_{\mu\in P(B(i))}\bigg\{\int_{A(i)}\int_{B(i)}  \mathbb{I}_\alpha w^*(i,a,b)\mu(db)\lambda(da)\bigg\}, g_2(i)\}, g_1(i)\} \nonumber \\
       &=&\max\{\min\{\mathbb{I}_\alpha w^*(i), g_1(i)\}, g_2(i)\}= \mathbb{T}_\alpha w^*(i),
\end{eqnarray}
This, together with (\ref{1}), implies $w^*(i)=\max\{\min\{ \mathbb{I}_\alpha w^*(i), g_2(i)\}, g_1(i)\}\geq g_1(i)$ and $w^*(i)\leq \max\{g_2(i),g_1(i)\}$ for all $i\in S$. Thus, by Theorem \ref{Th-4.1}(a) we see (b) is true.

(c)  For any $i\in S$, by (\ref{W}) we see that  $\max\{g_2(i),g_1(i)\} \geq w_n(i)$ for all $n\geq 1$. Moreover, by (b) we have $w^*(i)=J(i)=u^*(i)$, which, together with the fact that  $w_n(i) \downarrow J(i)$ and $\hat u_n(i)\uparrow J(i)$ (as $n\to\infty$), gives  $w_n(i)\geq w^*(i)=u^*(i)\geq \hat u_n(i)$ for $n\geq 0$.
\end{proof}

 Given any $i\in S$, concerning  calculation of $w_n(i)$ in (\ref{W}) and $\hat u_n(i)$ in (\ref{Un}), it suffices to compute  $\mathbb{I}_\alpha u(i)$  for any $u\in B_{V_0}(S)$, which can be obtained  by the following linear programming (LP) for a zero-sum matrix game.

The primal program:
\begin{eqnarray}
 && \max_{\phi,v} v  \nonumber \\
 &&\left\{ \begin{array}{lllll}
&v\leq  \sum_{a\in A(i)}  \mathbb{I}_{\alpha}u(i,a,b)\phi(a),  \ \  b\in B(i) \label{LP-1} \\
&\sum_{a\in A(i)} \phi(a)=1 \\
&\phi(a)\geq 0, a\in A(i),
\end{array} \right.
\end{eqnarray}
where $\mathbb{I}_{\alpha}u(i,a,b)$ is given in (\ref{I-a}).

Moreover, the dual program:
\begin{eqnarray}
 && \min_{\psi,z}   \nonumber \\
 &&\left\{ \begin{array}{lllll}
&  z\geq  \sum_{b\in B(i)}  \mathbb{I}_{\alpha}u(i,a,b)\psi(b) , \ \  a\in A(i) \label{DP-1}  \\
& \sum_{b\in B(i)} \psi(b)=1 \\
& \psi(b)\geq 0, b\in B(i).
\end{array} \right.
\end{eqnarray}
When  $A(i)$ and $B(i)$ are all finite, the solutions to the  primal and dual programs (\ref{LP-1}) and (\ref{DP-1}) exist and may depend on the given $u,i$. We denote the solutions by $\phi_u(\cdot|i)$ and $\psi_u(\cdot|i)$  respectively, which
can be obtained by   the well-known simplex method, and which  is a Nash equilibrium for the payoff function $\mathbb{I}_\alpha u(i,a,b)$, see  \cite[Section 2.4]{B13} for instance. Thus,
 \begin{eqnarray}
\mathbb{I}_\alpha u(i)=\sum_{a\in A(i)}\sum_{b\in B(i)} \mathbb{I}_\alpha u(i,a,b)\phi_u(a|i)\psi_u(b|i). \label{AD}
 \end{eqnarray}
By replacing $u$ in (\ref{AD}) with   $w_n (\hat u_n)$, we can obtain $\mathbb{I}_\alpha w_n(i) $ and $\mathbb{I}_\alpha \hat u_n(i)$, which are used to get
\begin{eqnarray}
w_{n+1}(i)=\max\{\min\{\mathbb{I}_\alpha w_n(i), g_2(i)\}, g_1(i)\}, \ \ \ \  \hat u_{n+1}(i)=\max\{\min\{\mathbb{I}_\alpha \hat u_n(i), g_2(i)\}, g_1(i)\}. \label{wu}
\end{eqnarray}
By   $w_n(i)$ and $\hat u_n(i)$,  we have the following   results on the computation of the value of the game.
\begin{thm}\label{Th-5.2} Under Assumptions \ref{As-1}, \ref{As-2}, and \ref{As-3}, for the sequences  $\{\hat u_n\}$ and $\{w_n\}$ above and any $\varepsilon>0$, the following assertions hold.
\begin{description}
\item[(a)] Given any $i\in S$, if $w_n(i)-\hat u_n(i)<\epsilon$ for some $n\geq 0$, then $0\leq J(i)-\hat u_n(i)<\varepsilon.$
\item[(b)] If the set $S_*:=\{i\in S|g_1(i) \not=g_2(i)\}$ is finite, then
\begin{description}
\item[$(b_1$)] $w_n(i)=\hat u_n(i)=J(i)$ for all $i\not\in S_*$ and $n\geq 1$;
\item[$(b_2$)]  there exists an integer $\tilde n$, such that $0\leq J(i)-\hat u_{\tilde n}(i)<\varepsilon$  for all $i\in S$.
 \end{description}
  \end{description}
 \end{thm}
\begin{proof} (a)  Since $w_n(i)\geq J(i)\geq \hat u_n(i)$ (by Theorem \ref{Th-5.1}(c)), (a) is true.

 (b) Since $g_2(i)=g_1(i)$ for any $i\not\in S_*$, it follows from   Theorem \ref{Th-5.1}(c) that $J(i)=\hat u_n(i)=w_n(i)$ for all $n\geq 1$ and $i\not\in S_*$. Thus,  since $S_*$  is finite, by (a) and  Theorem \ref{Th-5.1} we see that (b) is true.
 \end{proof}

 For the case of finite $S_*$ which is naturally  satisfied when $S$ is finite, Theorem \ref{Th-5.2}(b) shows that an approximation of the value $J(i)$  of the game  within any given error  can be obtained by  the following algorithm.

	{\bf Algorithm-I (Approximation algorithm of the value of the game):}
  \begin{itemize}
	\item[\rm {  Step 1}] (Initialization):  Input an accuracy  $\varepsilon>0$, take $w_0(i)$ as in (\ref{W}) and $\hat u_0(i)=g_1(i)$.
	\item[\rm {  Step 2}] (Value iteration): Compute $ w_n(i)$ and $\hat u_n(i)$ by (\ref{LP-1})-(\ref{wu}).
		\item[\rm  {  Step 3}] (Stop rule):  If $w_n(i)-\hat u_n(i)\leq \varepsilon$ for all $i\in S$, go to Step 4.
		Otherwise, go to Step 2 by replacing $n$ with $n+1$.		
	\item[\rm  { Step 4}] (Approximate value): Let $J_{\varepsilon}(i)=\hat u_n(i)$, and thus $0\leq J(i)-J_\varepsilon(i)\leq\varepsilon$, where $J_\epsilon(i)$ is called an $\varepsilon$-approximate value of the game.
 \end{itemize}

\subsection{Computation of $\varepsilon$-Nash equilibrium}\label{value-calculation}

Using the   $J_\varepsilon(i)$ above, in this subsection we will give an algorithm for computing $\varepsilon$-Nash equilibrium.

 Suppose that $\|q\|:=\sup_{i\in S}q(i)<\infty$.  Given any $\varepsilon>0$,   take an  integer $\tilde n$ from   algorithm I above,  such that,
\begin{eqnarray}
0\leq J(i)-J_{\varepsilon}(i)\leq\frac{\alpha \varepsilon}{6(1+\alpha)(1+\|q\|)} \ \ \forall i\in S,  \ \  \ {\rm where}  \ J_{\varepsilon}(i):=\hat u_{\tilde n}(i). \label{TY}
\end{eqnarray}
  Then, by Theorems \ref{Th-5.1} and \ref{Th-5.2}, we have
\begin{eqnarray}
g_1(i)\leq J_{\varepsilon}(i)\leq \max\{g_1(i),g_2(i)\}   \ {\rm for\ } i\in S;  \ \   \ J_{\varepsilon}(i)=g_2(i)=g_1(i) \  \ {\rm for } \ i\not\in S_*.\label{C}
\end{eqnarray}
Using $J_\varepsilon(i)$, we define the following corresponding  two stopping:
\begin{eqnarray}
 \phi^1_\varepsilon:=\inf\{t|x_t\in D^1_\varepsilon\}; \ \ \ \ \phi^2_\varepsilon:=\inf\{t|x_t\in D^2_\varepsilon\}, \label{4.2d}
\end{eqnarray}
where $\inf\emptyset:=+\infty$, and
\begin{eqnarray}
&& D_\varepsilon^1:=\{i\in S:\ g_1(i)-J_\varepsilon(i)\geq -\frac{\varepsilon}{4}\}; \  \ \  D_\varepsilon^2:=\{i\in S:\ g_2(i)-J_\varepsilon(i)\leq \frac{\varepsilon}{4}\} \label{4.3d}.
 \end{eqnarray}
Moreover, using  \cite[Section 2.4]{B13} and solving  (\ref{LP-1}) and (\ref{DP-1}) with $u(i):=J_\varepsilon(i)$, we can obtain  $\pi^1_\varepsilon(\cdot|i),\pi^2_\varepsilon(\cdot|i)$ (depending on $J_\varepsilon(i)$), such that   $(\pi^1_\varepsilon,\pi^2_\varepsilon)\in \Pi^1_s\times \Pi_s^2$ and
  \begin{eqnarray}
  \mathbb{H} J_\varepsilon(i) &=&\inf_{\mu\in P(B(i))}\Big\{r(i,\pi^1_\varepsilon,\mu)+\sum_{j\in S} J_\varepsilon(j)q(j|i,\pi^1_\varepsilon,\mu) \Big\} \label{4-6a}\\
                             &=&\sup_{\lambda\in P(A(i))}\Big\{r(i,\lambda,\pi^2_\varepsilon)+\sum_{j\in S} J_\varepsilon(j)q(j|i,\lambda,\pi^2_\varepsilon) \Big\}    \ \ \ \forall \ i\in S. \label{4-6b}
                                                          \end{eqnarray}

We next give the result on the computation of $\epsilon$-Nash equilibrium.

\begin{thm}\label{Th-5.3} {\rm  Under Assumptions \ref{As-1} and \ref{As-2}, suppose that the  sets $S_*:=\{i\in S|g_2(i) \not=g_1(i)\}, A(i), B(i) (i\in S)$ are finite  and  $\|q\|:=\sup_{i\in S}q(i)<\infty$. Then, for any $\varepsilon>0$, the  pair of strategies  $(\pi^1_\varepsilon,\phi^1_\varepsilon;\pi^2_\varepsilon,\phi^2_\varepsilon)$  is  an  $\varepsilon$-Nash equilibrium.}
\end{thm}
\begin{proof}  Since $J(i)=u^*(i)$ for all $i\in S$ (by Theorem \ref{Th-5.1}), by  Lemma \ref{Le-4.1}(a) we have
\begin{eqnarray}
J(i)=\max\{\min\{\frac{\mathbb{H} J(i)-\alpha J(i)}{\alpha+M_0V_0(i)}+J(i), g_2(i)\}, g_1(i)\} \ \ \ \ \forall i\in S. \label{ML}
\end{eqnarray}
Let $\Delta_\varepsilon(i):=J(i)-J_\epsilon(i)$ for all $i\in S$. Then,  by  (\ref{ML}) we have, for each $s \geq 0$,
\begin{eqnarray}
\max\{\min\{\frac{\mathbb{H} J(x_s)-\alpha J(x_s)}{\alpha+M_0V_0(x_s)}, g_2(x_s)-J_\varepsilon(x_s)-\Delta_\varepsilon(x_s)\}, g_1(x_s)-J_\varepsilon(x_s)-\Delta_\varepsilon(x_s)\}=0. \ \ \  \ \ \ \ \label{JJ}
\end{eqnarray}
On the other hand, by  (\ref{4.2d})-(\ref{4.3d}) and $0\leq\Delta_\varepsilon(x_s)<\frac{\varepsilon}{6}$ for all $s\geq 0$,  we have
\begin{eqnarray*}
&& g_1(x_{\phi^1_\varepsilon})-J_\varepsilon(x_{\phi^1_\varepsilon})\geq -\frac{\varepsilon}{4}, \ \ \ \ \ \  g_1(x_s)-J_\varepsilon(x_s)-\Delta_\varepsilon(x_s)<-\frac{\varepsilon}{4}<0  \ \ \ \forall s<\phi^1_\varepsilon, \  \ \ \   \ \ \label{4.10d-1}\\
&& g_2(x_{\phi^2_\varepsilon})-J_\varepsilon(x_{\phi^2_\varepsilon})\leq \frac{\varepsilon}{4}, \ \ \ \ \ \  g_2(x_s)-J_\varepsilon(x_s)-\Delta_\varepsilon(x_s)>\frac{\varepsilon}{4}-\frac{\varepsilon}{6}>0  \ \ \ \forall s<\phi^2_\varepsilon, \ \ \   \ \ \label{4.10d}
 \end{eqnarray*}
which, together with (\ref{JJ}), give
\begin{eqnarray*}
J_\varepsilon(x_{\phi^1_\varepsilon})\leq g_1(x_{\phi^1_\varepsilon})+\frac{\varepsilon}{4}, &\min\{\frac{\mathbb{H} J(x_s)-\alpha J(x_s)}{\alpha+M_0V_0(x_s)},g_2(x_s)-J_\varepsilon(x_s)-\Delta_\varepsilon(x_s)\}=0 \ \ \ \forall s<\phi^1_\varepsilon,   \ \label{J-A} \\
J_\varepsilon(x_{\phi^2_\varepsilon})\geq g_2(x_{\phi^2_\varepsilon})-\frac{\varepsilon}{4}, &\max\{\frac{\mathbb{H} J(x_s)-\alpha J(x_s)}{\alpha+M_0V_0(x_s)}, g_1(x_s)-J_\varepsilon(x_s)-\Delta_\varepsilon(x_s)\}=0 \ \ \ \forall s<\phi^2_\varepsilon.  \ \label{JJ-A}
\end{eqnarray*}
Thus, we have
 \begin{eqnarray}
&& J_\varepsilon(x_{\phi^1_\varepsilon})\leq g_1(x_{\phi^1_\varepsilon})+\frac{\varepsilon}{4}, \ \ \  \alpha J(x_s)\leq \mathbb{H} J(x_s), \ \  \ g_2(x_s)\geq J_\varepsilon(x_s)+\Delta_\varepsilon(x_s)\   \ \forall s<\phi^1_\varepsilon, \ \ \ \ \ \   \ \ \label{4.10d-1}\\
&& J_\varepsilon(x_{\phi^2_\varepsilon})\geq g_2(x_{\phi^2_\varepsilon})-\frac{\varepsilon}{4}, \ \ \  \alpha J(x_s)\geq \mathbb{H} J(x_s), \ \ \  g_1(x_s)\leq J_\varepsilon(x_s)+\Delta_\varepsilon(x_s) \  \ \forall s<\phi^2_\varepsilon. \ \ \ \ \ \ \   \ \ \label{4.10d}
 \end{eqnarray}
 Let $d_\varepsilon(i):=\mathbb{H}J(i)-\mathbb{H}J_\varepsilon(i)$  for all $i\in S$. Then,  by (\ref{Sa}),  (\ref{C}) and (\ref{TY})  we have
\begin{eqnarray}
0\leq d_\varepsilon(i)\leq\sup_{\lambda\in P(A(i))} \sup_{\mu\in P(B(i))}\sum_{j\in S_*} |(J(j)-J_\varepsilon(j))q(j|i,\lambda,\mu)|\leq \frac{\alpha \varepsilon}{3(1+\alpha)} \ \ \ \ \forall i\in S. \ \ \ \  \label{d}
\end{eqnarray}
Therefore, for any  $\pi^k \in \Pi^k, \phi^k \in \Phi (k=1,2), s<\phi^1_\varepsilon,\omega\in \Omega$, by (\ref{4-6a}) and (\ref{4.10d-1})  we have
\begin{eqnarray}
 \alpha J_\epsilon(x_s)&\leq&\mathbb{H} J_\epsilon(x_s)-\alpha\Delta_\varepsilon(x_s)+d_\varepsilon(x_s)  \nonumber  \\
                       &\leq &r(x_s,\pi^1_\varepsilon,\pi^2(\cdot|\omega,s))+\int_S \int_B J_\varepsilon(j)q(j|x_s,\pi^1_\varepsilon,\pi^2(\cdot|\omega,s))-\alpha\Delta_\varepsilon(x_s)+d_\varepsilon(x_s). \ \ \ \  \label{K}
\end{eqnarray}
Set $\rho_\varepsilon(i):=-\alpha\Delta_\varepsilon(i)+d_\varepsilon(i)$ for all $i\in S$, then by (\ref{TY}) and (\ref{d}) we have
\begin{eqnarray}
-\frac{\varepsilon}{6}\leq \mathbb{E}_i^{\pi^1,\pi^2}\left[\int_{0}^{\phi^1\wedge\phi^2} \int_{A}\int_{B}e^{-\alpha s}\rho_\varepsilon(x_s)\pi^1(da|\omega,s)\pi^2(db|\omega,s)ds \right]\leq \frac{\varepsilon}{3} \ \ \ \forall i\in S. \ \ \ \ \ \label{VR}
\end{eqnarray}
Thus,  by (\ref{K})-(\ref{VR}) and Lemma 3.2 in \cite{GZ-19}, we have
\begin{eqnarray}
 J_\varepsilon(i)&\leq&\mathbb{E}_i^{\pi^1_\varepsilon,\pi^2}\left[\int_{0}^{\phi^1_\varepsilon\wedge\phi^2\wedge T} \int_{A}\int_{B}e^{-\alpha s} [r(x_s,a,b)+\rho_\varepsilon(x_s)]\pi^1_\varepsilon(da|x_s)\pi^2(db|\omega,s)ds \right] \ \ \ \ \ \ \ \ \ \  \nonumber \\
&&  +\mathbb{E}_i^{\pi^1_\varepsilon,\pi^2}\left[e^{-\alpha(\phi^1_\varepsilon\wedge\phi^2\wedge T)}J_\varepsilon(x_{\phi^1_\varepsilon\wedge\phi^2\wedge T})\right]   \nonumber \\
&=&\mathbb{E}_i^{\pi^1_\varepsilon,\pi^2}\left[\int_{0}^{\phi^1_\varepsilon\wedge\phi^2\wedge T} \int_{A}\int_{B}e^{-\alpha s} [r(x_s,a,b)+\rho_\varepsilon(x_s)]\pi^1_\varepsilon(da|x_s)\pi^2(db|\omega,s)ds \right] \ \ \ \ \ \ \ \ \ \  \nonumber \\
& &  +\mathbb{E}_i^{\pi^1_\varepsilon,\pi^2}\left[e^{-\alpha(\phi^1_\varepsilon\wedge\phi^2\wedge T)} \left(J_\varepsilon(x_{\phi^1_\varepsilon\wedge T})I_{\{\phi^1_\varepsilon\leq\phi^2\}}+J_\varepsilon(x_{\phi^2\wedge T})I_{\{\phi^1_\varepsilon>\phi^2\}}\right)\right]   \     \forall i\in S, T>0. \ \ \ \ \ \   \label{TT}
\end{eqnarray}
By (\ref{4.10d-1}), (\ref{VR}), and  (\ref{TT}) with $T\to\infty$, we have
\begin{eqnarray}
J_\varepsilon(i)&\leq&\mathbb{E}_i^{\pi^1_\varepsilon,\pi^2}\left[\int_{0}^{\phi^1_\varepsilon\wedge\phi^2} \int_{A}\int_{B}e^{-\alpha s} r(x_s,a,b)\pi^1_\varepsilon(da|x_s)\pi^2(db|\omega,s)ds \right]+\frac{\varepsilon}{3} \nonumber \\
&&\ +\mathbb{E}_i^{\pi^1_\varepsilon,\pi^2}\left[e^{-\alpha(\phi^1_\varepsilon\wedge\phi^2)} \left(J_\varepsilon(x_{\phi^1_\varepsilon})I_{\{\phi^1_\varepsilon\leq\phi^2\}}+J_\varepsilon(x_{\phi^2})I_{\{\phi^1_\varepsilon>\phi^2\}}\right)\right]  \label{HK} \\
&\leq&\mathbb{E}_i^{\pi^1_\varepsilon,\pi^2}\left[\int_{0}^{\phi^1_\varepsilon\wedge\phi^2} \int_{A}\int_{B}e^{-\alpha s} r(x_s,a,b)\pi^1_\varepsilon(da|x_s)\pi^2(db|\omega,s)ds \right]+ \frac{\varepsilon}{3} \nonumber \\
&&\ +\mathbb{E}_i^{\pi^1_\varepsilon,\pi^2}\left[e^{-\alpha(\phi^1_\varepsilon\wedge\phi^2)} \left( (g_1(x_{\phi^1_\varepsilon})+\frac{\varepsilon}{4})I_{\{\phi^1_\varepsilon\leq\phi^2\}}+(g_2(x_{\phi^2})-\Delta_{\varepsilon}(x_{\phi^2}))I_{\{\phi^1_\varepsilon>\phi^2\}}\right)\right]  \nonumber \\
&\leq &J(i,\pi^1_\varepsilon,\phi^1_\varepsilon,\pi^2,\phi^2)+\frac{7}{12}\varepsilon,
\end{eqnarray}
which, together with $J_\varepsilon(i)>J(i)-\frac{\varepsilon}{6}$, gives
\begin{eqnarray}
J(i,\pi^1_\varepsilon,\phi^1_\varepsilon,\pi^2,\phi^2) \geq J(i)-\varepsilon  \ \ \ \ \ \forall (\pi^2,\phi^2)\in \Pi^2\times \Phi. \label{A-1}
\end{eqnarray}
Using (\ref{4.10d}), (\ref{VR}), (\ref{4-6b}) and $J_\varepsilon(i)\geq J(i)-\frac{\varepsilon}{6}\geq g_1(i)-\frac{\varepsilon}{6}$, as the arguments of (\ref{HK}), we have
\begin{eqnarray*}
J_\varepsilon(i)&\geq&\mathbb{E}_i^{\pi^1,\pi^2_\varepsilon}\left[\int_{0}^{\phi^1\wedge\phi^2_\varepsilon} \int_{A}\int_{B}e^{-\alpha s} r(x_s,a,b)\pi^1(da|\omega,s)\pi^2_\varepsilon(db|x_s)ds \right]-\frac{\varepsilon}{6} \nonumber \\
&&\ +\mathbb{E}_i^{\pi^1,\pi^2_\varepsilon}\left[e^{-\alpha(\phi^1\wedge\phi^2_\varepsilon)} \left(J_\varepsilon(x_{\phi^1})I_{\{\phi^1\leq\phi^2_\varepsilon\}}+J_\varepsilon(x_{\phi^2_\varepsilon})I_{\{\phi^1>\phi^2_\varepsilon\}}\right)\right]  \nonumber \\
&\geq&\mathbb{E}_i^{\pi^1,\pi^2_\varepsilon}\left[\int_{0}^{\phi^1\wedge\phi^2_\varepsilon} \int_{A}\int_{B}e^{-\alpha s} r(x_s,a,b)\pi^1(da|\omega,s)\pi^2_\varepsilon(db|x_s)ds \right]-\frac{\varepsilon}{6} \nonumber \\
&&\ +\mathbb{E}_i^{\pi^1,\pi^2_\varepsilon}\left[e^{-\alpha(\phi^1\wedge\phi^2_\varepsilon)} \left( (g_1(x_{\phi^1})-\frac{\varepsilon}{6})I_{\{\phi^1\leq\phi^2_\varepsilon\}}+(g_2(x_{\phi^2_\varepsilon})-\frac{\varepsilon}{4})I_{\{\phi^1>\phi^2_\varepsilon\}}\right)\right], \nonumber
\end{eqnarray*}
which, together with $0\leq J(i)-J_\varepsilon(i)<\frac{\varepsilon}{6}$, gives
\begin{eqnarray}
J(i,\pi^1,\phi^1,\pi^2_\varepsilon,\phi^2_\varepsilon) \leq J(i)+\varepsilon \ \ \ \ \ \forall (\pi^1,\phi^1)\in \Pi^1\times \Phi. \label{A-21}
\end{eqnarray}
By  (\ref{A-1}) and (\ref{A-21}), we obtain that
\begin{eqnarray*}
 \inf_{(\pi^2,\phi^2)\in\Pi_2\times \Phi}J(i,\pi^1_\varepsilon,\phi^1_\varepsilon,\pi^2,\phi^2) \geq J(i)-\varepsilon, \  {\rm and}  \ \sup_{(\pi^1,\phi^1)\in\Pi_1\times \Phi} J(i,\pi^1,\phi^1,\pi^2_\varepsilon,\phi^2_\varepsilon) \leq J(i)+\varepsilon.
\end{eqnarray*}
This means the   $(\pi^1_\varepsilon,\phi^1_\varepsilon;\pi^2_\varepsilon,\phi^2_\varepsilon)$  is  an  $\varepsilon$-Nash equilibrium.
 \end{proof}
 From the proof of Theorem \ref{Th-5.2}, we  next give  an algorithm for computing  $\varepsilon$-Nash equilibrium.

	{\bf Algorithm-II (On the computation of $\varepsilon$-Nash equilibrium):}
  \begin{itemize}
\item[\rm{Step 1}] (Initialization):  Input an accuracy  $\varepsilon>0$, Algorithm-I is used to obtain $J_\varepsilon(i)$ satisfying (\ref{TY});
\item[\rm{Step 2}] (Constrain sets): Take $D_\varepsilon^1:=\{i\in S:\ g_1(i)-J_\varepsilon(i)\geq-\frac{\varepsilon}{4}\};   D_\varepsilon^2:=\{i\in S:\ g_2(i)-J_\varepsilon(i)\leq \frac{\varepsilon}{4}\}$;
\item[\rm{Step 3}] ($\varepsilon$-optimal policies): Solving  (\ref{LP-1}) and (\ref{DP-1}) with $u(i):=J_\varepsilon(i)$ gives $\pi^1_\varepsilon(\cdot|i),\pi^2_\varepsilon(\cdot|i);$
\item[\rm{Step 4}] ($\varepsilon$-optimal stopping):  Construct stopping: $\phi^1_\varepsilon:=\inf\{t|x_t\in D^1_\varepsilon\}, \ \phi^2_\varepsilon:=\inf\{t|x_t\in D^2_\varepsilon\}$;	
\item[\rm{Step 5}] ($\varepsilon$-Nash equilibrium): The strategies $(\pi^1_\varepsilon,\phi^1_\varepsilon;\pi^2_\varepsilon,\phi^2_\varepsilon)$ is $\varepsilon$-Nash equilibrium.
 \end{itemize}
In particular, for the finite model, all the conditions for Theorem \ref{Th-5.1} are obviously satisfied.  Thus, by Theorem \ref{Th-5.3}  we have the following fact.
\begin{cor}\label{cor-rho} {\rm When $S,$  $A(i)$  and $B(i)$ are all finite. Then, for any $\varepsilon>0$, an $\varepsilon$-Nash equilibrium $(\pi^1_\varepsilon,\phi^1_\varepsilon;\pi^2_\varepsilon,\phi^2_\varepsilon)$ can be obtained by the   algorithms I and II.}
\end{cor}

\section{An example}

\begin{exm}\label{Ex-6-1} {\rm Consider a controlled birth-death system with a population size $M^*(\geq 2)$, which has a possitive birth rate $\lambda$ and a positive death rate $\mu$. Suppose that there are two controllers in this system, denoted as  player 1 and player 2, who can control the birth and death rates respectively.  Basing on the  population size $i$ of  the system at any time, which is defined to as  a  state of the system, player
1 can control the birth rate by taking some action $a$ from a finite subset  $A(i)$ of $[-\lambda,\lambda]$, which
will result in an increasing/decreasing birth rate equal to $\lambda i+a$, and which  also result in a payoff rate denoted as $r(i,a)$ for player 1. On the other hand, player 2 can change the death rate by choosing some action $b$ from a finite subset  $B(i)$ of $[-\mu,\mu]$, which will result in an varying death rate given by $\mu i+b$, and which results in a payoff  rate denoted by $c(i,b)$.  If the population size of the system is $i$, then it generates a payoff at the rate $R(i)$ for player 1. Moreover, at any time both the players have the
option of quitting the system. If player 1 decides to quit when the
state of the system is $i$, then he/she gets a payoff  $g_1(i)$, whereas if player 2 decides
to quit, then he/she   incurres a payoff  $g_2(i)$.  Player $1$  tries to maximize her
accumulated expected discounted reward, while player 2 wishes to minimize the same.}
\end{exm}
Now this system can easily be modeled via the game
model in (\ref{2.1}), where the state space is $S=\{0,1,\cdots, M^*\}$, the action sets at state $i$ are $A(i)$ and $B(i)$, and it is natural to assume that $A(0)$ is  a finite subset of  $(0,\lambda]$, $B(0)=\{0\}$. In particular, when $M^*<\infty$, it is reasonable to to let $A(M^*):=\{0\}$ and $B(M^*)\subset (0,\mu]$. Take the action spaces as  $A:=\cup_{i\in S} A(i)$ and $B:=\cup_{i\in S} B(i)$. 

(i) For the case of $M^*=\infty$, the transition rates are given
by
$$q(1|0,a,b) =a, \ q(0|0,a,b)=-a, \ q(j|0,a,b)=0  (j>1)  \ \ \ \forall a\in A(0), b\in B(0),$$
\begin{align}\label{Ex-1}
	&{\rm  For \ }  i\geq 1, a\in A(i), b\in B(i):  \ \ \   q(j|i,a,b) = \left\{
	\begin{array}{ll}		
\lambda i+a, &     j=i+1\\
	-\lambda i-\mu i-a-b, &    i=j   \\	
	\mu i+b, &   j=i-1\\
0 & otherwise.
	\end{array}
	\right.
\end{align}
(ii) When $M^*<\infty$, the transition rates are given
by
$$q(1|0,a,b) =a, \ q(0|0,a,b)=-a, \ q(j|0,a,b)=0  (j>1)  \ \ \ \forall a\in A(0), b\in B(0),$$
$$ q(M^*-1|M^*,0,b)=-q(M^*|M^*,0,b)=\mu M^*+b, \ q(j|M^*,0,b)=0(0\leq j\leq M^*-2)  \  \forall b\in B(M^*),$$
\begin{align}\label{Ex-2}
	&{\rm  For \ }  1\leq i\leq M^*-1, a\in A(i), b\in B(i):  \ \ \   q(j|i,a,b) = \left\{
	\begin{array}{ll}		
\lambda i+a, &     j=i+1\\
	-\lambda i-\mu i-a-b, &    i=j  \\	
	\mu i+b, &   j=i-1\\
0 & otherwise.
	\end{array}
	\right.
\end{align}
Naturally,   the  payoff  function of this game  is given by $r(i,a,b):=R(i)+r(i,a)+c(i,b).$ And the terminal payoff functions are given by $g_1(i)$ and $g_2(i)$.

Example \ref{Ex-6-1} highlights the importance of
the game model in this paper, and has  following facts.

\begin{prop}\label{Pro-6-1} {\rm Supposed that  $|R(i)|+|r(i,a)|+|c(i,b)|+|g_2(i)|+|g_1(i)| \leq L (i+1)$ for all $(i,a,b)\in K$, with  some constant $L>0$. Then, for Example  \ref{Ex-6-1}, the following assertions hold.
\begin{description}
\item[(a)] If  $M^*=\infty$ and $\alpha>\lambda-\mu$, then   the value and a Nash equilibrium for this example exist.
\item[(b)] If the capacity $M^*$ is finite, then,  for any $\varepsilon>0$, an $\varepsilon$-Nash equilibrium $(\pi^1_\varepsilon,\phi^1_\varepsilon;\pi^2_\varepsilon,\phi^2_\varepsilon)$ can be obtained by the  algorithms I-II.
\end{description}}
\end{prop}
\begin{proof}  Since (b) follows from  Corollary \ref{cor-rho}, the rest is to verify (a). In fact, since $A(i)$ and $B(i)$ are all finite, Assumption \ref{As-3} is satisfied. To verify Assumptions \ref{As-1} and \ref{As-2}, let $V_0(i)=1+i, V_1(i)=(1+i)^2$ for all $i\in S$. Then,
\begin{eqnarray}
\sum_{j\in S} q(j|0,a,0)V_0(j)=a\leq  (\lambda-\mu)V_0(0)+\mu; \  \sum_{j\in S} q(j|0,a,0)V_1(j)=3a\leq 3\lambda V_1(0) \  \forall a\in A(0). \label{E-0}
\end{eqnarray}
Moreover,for each $i\geq 1, a\in A(i), b\in B(i)$,  by (\ref{Ex-1}) we have
\begin{eqnarray}
\sum_{j\in S} q(j|i,a,b)V_0(j)&=&(\mu i+b)i-(\lambda i+\mu i+a+b)(i+1)+(\lambda i+a)(i+2) \nonumber \\
                              &=& (\lambda-\mu)V_0(i)-\lambda+\mu+a-b \nonumber \\
                              &\leq& (\lambda-\mu)V_0(i)+2\mu \ \ \ \ \forall  a\in A(i), b\in B(i). \label{E-1}
\end{eqnarray}
\begin{eqnarray}
\sum_{j\in S} q(j|i,a,b)V_1(j)&=&(\mu i+b)i^2-(\lambda i+\mu i+a+b)(i+1)^2+(\lambda i+a)(i+2)^2 \nonumber \\
                              &=& 2(\lambda i+a)i+3(\lambda i+a)-2(\mu i+b)i-(\mu i+b) \nonumber   \\
                               &\leq& 3\lambda V_1(i) \ \ \ \ \forall i\geq 1, a\in A(i), b\in B(i).\label{E-2}
\end{eqnarray}
Thus, by (\ref{E-0})--(\ref{E-2}) we see that Assumption \ref{As-1} is satisfied. Moreover,  since $q(i)\leq 2(\lambda+\mu)(i+1)$,   we let $M_1=2(\lambda+\mu)$ and see that Assumption \ref{As-2} holds. Thus, (a) follows from Theorem  \ref{Th-4.1}.
\end{proof}
\begin{rem} \label{Rem-6.1}{\rm   Obviously, from the condition in Proposition \ref{Pro-6-1}  we see that the payoff functions in Example \ref{Ex-6-1} with an infinite $M^*$  are allowed to be unbounded from above and from below. Therefore, the assumption of nonnegative reward rates  in  \cite{PS-20} is not satisfied for this example.  This means that our conditions are indeed different from those in \cite{PS-20}.}
\end{rem} \label{Re-3.1}

\section*{Acknowledgement}
This work was partly supported by the National Key Research and Development Program of China
(2022YFA1004600) and NSFC (12301170).

\section*{Data availability statement}
The authors declare that no data were used in this study. All results are derived from theoretical analysis and mathematical derivations.

\section*{Disclosure of interest}
The authors report there are no competing interests to declare.

\section*{Declaration of generative AI use}
The authors report generative AI was not used in their research or preparation of this manuscript.

\end{document}